\documentclass[12pt]{amsart}
\usepackage{amsmath,amssymb,amsbsy,amsfonts,amsthm,latexsym, mathtools,amsopn,amstext,amsxtra,euscript,amscd,mathrsfs,color,bm, cite,multirow,tabularx}
\usepackage{graphicx} 
\usepackage{todonotes,dirtytalk}   
\usepackage{url}
\usepackage[colorlinks,linkcolor=blue,anchorcolor=blue,citecolor=blue]{hyperref}
\usepackage{color}
\usepackage{comment}
\allowdisplaybreaks

\begin{document}
\newtheorem{problem}{Problem}
\newtheorem{theorem}{Theorem}
\newtheorem{lemma}[theorem]{Lemma}
\newtheorem{crit}[theorem]{Criterion}
\newtheorem{claim}[theorem]{Claim}
\newtheorem{cor}[theorem]{Corollary}
\newtheorem{prop}[theorem]{Proposition}
\newtheorem{definition}{Definition}
\newtheorem{question}[theorem]{Question}
\newtheorem{Note}[theorem]{Notation}

\theoremstyle{remark} 
\newtheorem*{note}{Note}
\newtheorem*{rem}{Remark}

\def\cA{{\mathcal A}}
\def\cB{{\mathcal B}}
\def\cC{{\mathcal C}}
\def\cD{{\mathcal D}}
\def\cE{{\mathcal E}}
\def\cF{{\mathcal F}}
\def\cG{{\mathcal G}}
\def\cH{{\mathcal H}}
\def\cI{{\mathcal I}}
\def\cJ{{\mathcal J}}
\def\cK{{\mathcal K}}
\def\cL{{\mathcal L}}
\def\cM{{\mathcal M}}
\def\cN{{\mathcal N}}
\def\cO{{\mathcal O}}
\def\cP{{\mathcal P}}
\def\cQ{{\mathcal Q}}
\def\cR{{\mathcal R}}
\def\cS{{\mathcal S}}
\def\cT{{\mathcal T}}
\def\cU{{\mathcal U}}
\def\cV{{\mathcal V}}
\def\cW{{\mathcal W}}
\def\cX{{\mathcal X}}
\def\cY{{\mathcal Y}}
\def\cZ{{\mathcal Z}}

\def\A{{\mathbb A}}
\def\B{{\mathbb B}}
\def\C{{\mathbb C}}
\def\D{{\mathbb D}}
\def\E{{\mathbb E}}
\def\F{{\mathbb F}}
\def\G{{\mathbb G}}
\def\I{{\mathbb I}}
\def\J{{\mathbb J}}
\def\K{{\mathbb K}}
\def\L{{\mathbb L}}
\def\M{{\mathbb M}}
\def\N{{\mathbb N}}
\def\O{{\mathbb O}}
\def\P{{\mathbb P}}
\def\Q{{\mathbb Q}}
\def\R{{\mathbb R}}
\def\S{{\mathbb S}}
\def\T{{\mathbb T}}
\def\U{{\mathbb U}}
\def\V{{\mathbb V}}
\def\W{{\mathbb W}}
\def\X{{\mathbb X}}
\def\Y{{\mathbb Y}}
\def\Z{{\mathbb Z}}

\def\ep{{\mathbf{e}}_p}
\def\eq{{\mathbf{e}}_q}
\def\cal#1{\mathcal{#1}}

\def\scr{\scriptstyle}
\def\\{\cr}
\def\({\left(}
\def\){\right)}
\def\[{\left[}
\def\]{\right]}
\def\<{\langle}
\def\>{\rangle}
\def\fl#1{\left\lfloor#1\right\rfloor}
\def\rf#1{\left\lceil#1\right\rceil}
\def\le{\leqslant}
\def\ge{\geqslant}
\def\eps{\varepsilon}
\def\mand{\qquad\mbox{and}\qquad}

\def\sssum{\mathop{\sum\ \sum\ \sum}}
\def\ssum{\mathop{\sum\, \sum}}
\def\ssumw{\mathop{\sum\qquad \sum}}

\def\vec#1{\mathbf{#1}}
\def\inv#1{\overline{#1}}
\def\num#1{\mathrm{num}(#1)}
\def\dist{\mathrm{dist}}

\def\fA{{\mathfrak A}}
\def\fB{{\mathfrak B}}
\def\fC{{\mathfrak C}}
\def\fU{{\mathfrak U}}
\def\fV{{\mathfrak V}}

\newcommand{\bflambda}{{\boldsymbol{\lambda}}}
\newcommand{\bfxi}{{\boldsymbol{\xi}}}
\newcommand{\bfrho}{{\boldsymbol{\rho}}}
\newcommand{\bfnu}{{\boldsymbol{\nu}}}

\def\GL{\mathrm{GL}}
\def\SL{\mathrm{SL}}

\def\Hba{\overline{\cH}_{a,m}}
\def\Hta{\widetilde{\cH}_{a,m}}
\def\Hb1{\overline{\cH}_{m}}
\def\Ht1{\widetilde{\cH}_{m}}

\def\flp#1{{\left\langle#1\right\rangle}_p}
\def\flm#1{{\left\langle#1\right\rangle}_m}

\def\Zm{\Z/m\Z}

\def\Err{{\mathbf{E}}}
\def\O{\mathcal{O}}

\def\cc#1{\textcolor{red}{#1}}
\newcommand{\commT}[2][]{\todo[#1,color=green!60]{Tim: #2}}
\newcommand{\commB}[2][]{\todo[#1,color=red!60]{Bryce: #2}}

\DeclarePairedDelimiter\ceil{\lceil}{\rceil}
\DeclarePairedDelimiter\floor{\lfloor}{\rfloor}

\newcommand{\comm}[1]{\marginpar{%
\vskip-\baselineskip 
\raggedright\footnotesize
\itshape\hrule\smallskip#1\par\smallskip\hrule}}
\newcolumntype{L}{>{\raggedright\arraybackslash}X}

\def\xxx{\vskip5pt\hrule\vskip5pt}

\def\dmod#1{\,\left(\textnormal{mod }{#1}\right)}


\title[Lehmer numbers that are or are not primitive roots modulo $p$]{On the existence of Lehmer numbers that are or are not primitive roots modulo a prime}

\author[K. Lelis]{Kieran Lelis}\thanks{}
\author[J. Punch]{James Punch}\thanks{}

\address{School of Science, The University of New South Wales Canberra, Australia}
\email{k.lelis@unsw.edu.au}
\address{School of Science, The University of New South Wales Canberra, Australia}
\email{j.punch@unsw.edu.au}

\pagenumbering{arabic}

\begin{abstract}
We say that $a$ is a Lehmer number modulo an odd prime $p$ if it and its inverse have opposite parity (where both are taken to be in $[1,p-1]$). Cohen and Trudgian \cite{CohenTrudgian2019} showed that apart from two exceptions, every $p$ admits a Lehmer number that is also a primitive root. We settle a question of Roy \cite{Roy24} by showing that all but three $p$ admit a Lehmer number that is \emph{not} a primitive root. We also show that all but two (resp.\ six) $p$ admit a pair (resp.\ triple) of consecutive Lehmer numbers. Finally, we show that for any $k\geq 2$, all sufficiently large $p$ admit $k$ consecutive Lehmer numbers that are also primitive roots.
\end{abstract}

\maketitle
\let\thefootnote\relax
\footnote{\textit{Affiliation}: School of Science, University of New South Wales, Canberra.}
\footnote{\textit{Corresponding author}: James Punch}

\section{Introduction}
For some odd prime $p$, some nonzero $a$ is a Lehmer number modulo $p$ if $a$ and its inverse $\bar{a}$ (both restricted to $[1,p-1]$) have opposite parity (see \cite[F12]{Guy2004}). Let $M_p$ be the number of Lehmer numbers modulo $p$; we might expect that $M_p\approx \frac{p-1}{2}$, which turns out to be correct. For odd integers $m\geq 3$, let \begin{align}\label{eq:Tm_def}T_m=\frac{2\sum_{j=1}^{\frac{m-1}{2}}\tan\left(\frac{\pi j}{m}\right)}{m\log{m}};\end{align} in fact, $T_m=\frac{2}{\pi}+O\left(\frac{1}{\log{m}}\right)$ as $m\rightarrow\infty$. Cohen and Trudgian \cite{CohenTrudgian2019} proved that $$\left\lvert M_p-\frac{p-1}{2} \right\rvert<T_p^2\cdot \sqrt{p} \log^2{p}$$ for primes $p>3$, and consequently that $M_p>0$ if and only if $p\notin\{3,7\}$; this makes explicit a result of Zhang \cite{Zhang93}.

They then asked about Lehmer numbers modulo $p$ that are also primitive roots modulo $p$; for brevity we call these LPRs (Lehmer primitive roots). With $N_p$ the number of LPRs modulo $p$, they showed that $$\left\lvert N_p-\frac{\varphi(p-1)}{2}\right\rvert <T_p^2\cdot \frac{\varphi(p-1)}{p-1}\cdot 2^{\omega(p-1)}\cdot \sqrt{p}\log^2{p},$$ where $\omega(n)$ is the number of distinct prime divisors of $n$. They used this to prove that $N_p>0$ if and only if $p\notin\{3,7\}$.

Roy \cite{Roy24} generalised these questions in several different ways. First, they studied Lehmer numbers modulo $p$ that are \emph{not} primitive roots modulo $p$ (LNPRs); let their number be $Q_p$. They proved that $$\left\lvert Q_p-\frac{p-1-\varphi(p-1)}{2}\right\rvert \leq T_p^2\cdot \frac{\varphi(p-1)}{p-1}\cdot 2^{\omega(p-1)+1}\cdot \sqrt{p}\log^2{p},$$ and that $Q_p>0$ whenever $p>3.05\times 10^{14}$ or $p\in[11,3.05\times 10^5]$. In the following theorem, we completely resolve the question of when $Q_p>0$.

\begin{theorem}\label{prop:Q_p}
    If $p$ is an odd prime, then $Q_p>0$ if and only if $p\not\in\{3,5,7\}$.
\end{theorem}

Let $M(p,k)$ be the number of $k$-consecutive Lehmer numbers in $[1,p-1]$; that is, the number of $a\in[1,p-k]$ such that $a, a+1,\ldots,a+k-1$ are all Lehmer numbers. Similarly, let $N(p,k)$ be the number of $k$-consecutive LPRs. Roy showed that $M(p,k)>0$ when $p>\exp(144k^3)$, and that for $k\geq 5$, $N(p,k)>0$ if $p>\exp\left(6.87^k\right)$. We improve these results in the following way.
\begin{theorem}\label{prop:BetterTheorem2}
    Let $p$ be an odd prime. We have $M(p,2)>0$ if and only if $p\notin \{3,7\}$, and $M(p,3)$ if and only if $p\notin \{3,5,7,11,19,31\}$.
    For an integer $k\geq 4$, we have $M(p,k)>0$ if $$\sqrt{p}>2.001k\left(1.988+\frac{2}{\pi}\log{p}\right)^{k+1}.$$
\end{theorem}

\begin{table}
    \centering
    \begin{tabular}{|c|cccccc|}
    \hline
       $k$ & 4 & 5 & 6 & 7 & 8 & 9\\ \hline
       Via \cite{Roy24}, $M(p,k)>0$ if $p>$  & $e^{9216}$ & $e^{18000}$ & $e^{31104}$ & $e^{49392}$ & $e^{73728}$ & $e^{104976}$\\ \hline
       Via Theorem \ref{prop:BetterTheorem2}, $M(p,k)>0$ if $p>$ & $e^{36.5}$ & $e^{45.9}$ & $e^{55.7}$ & $e^{65.8}$ & $e^{76.2}$ & $e^{86.8}$\\ \hline
    \end{tabular}
    \caption{Theorem 2 vs.\ \cite[Theorem 2]{Roy24} for integers $k\in[4,9]$} 
    \label{tab:Theorem2Compare}
\end{table}

\begin{table}
    \centering
    \begin{tabular}{|c|ccccccc|}
    \hline
       $k$ & 2 & 3 & 4 & 5 & 6 & 7 & 8 \\ \hline
       Via \cite{Roy24}, $N(p,k)>0$ if $p>$  & --- & --- & --- & $e^{15304}$ & $e^{105134}$ & $e^{722266}$ & $e^{4961968}$ \\ \hline
       Via Theorem \ref{prop:BetterTheorem3}, $N(p,k)>0$ if $p>$ & $e^{120}$ & $e^{448}$ & $e^{1896}$ & $e^{9555}$ & $e^{54306}$ & $e^{325089}$ & $e^{1978587}$\\ \hline
    \end{tabular}
    \caption{Theorem 3 vs.\ \cite[Theorem 3]{Roy24} for integers $k\in[2,8]$} 
    \label{tab:Theorem3Compare}
\end{table}

\begin{theorem}\label{prop:BetterTheorem3} 
    Let $p>10^{50}$ be prime and let $q=\log{p}$. For an integer $k\geq 2$, we have $N(p,k)>0$ if $$\frac{1}{2}>\frac{\log{(2.001k)}}{q}+\frac{0.906k}{\log{q}}+\frac{(k+1)\log\left(1.987+\frac{2}{\pi}q\right)}{q}.$$
\end{theorem}
\begin{rem}
        In Table \ref{tab:Theorem2Compare} (resp.\ Table \ref{tab:Theorem3Compare}), we compare Theorem \ref{prop:BetterTheorem2} (resp.\ Theorem \ref{prop:BetterTheorem3}) to the corresponding result in \cite{Roy24}. The blanks in Table \ref{tab:Theorem3Compare} occur because \cite[Theorem 3]{Roy24} applies only for $k\geq 5$.
\end{rem}

At several points in the proofs, we resort to computation. The code used is available on GitHub: \url{https://github.com/JP1681/Lehmer-numbers}.

\section{Some definitions and lemmas}
Let $\chi$ generate the group of Dirichlet characters modulo $p$. All other characters modulo $p$ are then of the form $\chi^{\ell}$ for some $\ell\in\{0,\ldots,p-2\}$. Let $\zeta_{p-1}$ be a primitive $(p-1)^\text{th}$ root of unity, and define $$\gamma_{\ell}(p-1):=\sum_{\substack{1\leq i \leq p-1\\ (i,p-1)\neq 1}}\zeta_{p-1}^{i\ell}\text{ and } \alpha_{\ell}(p-1):=\sum_{\substack{1\leq i \leq p-1\\ (i,p-1)=1}}\zeta_{p-1}^{i\ell};$$ note that these functions are independent of the primitive root chosen.

\begin{lemma}\label{prop:CTLemma1}\cite[Lemma 1]{CohenTrudgian2019}
For any odd integer $m\geq 3$, we have $$\frac{2}{\pi}\left(1+\frac{0.548}{\log{m}}\right)<T_m<\frac{2}{\pi}\left(1+\frac{1.549}{\log{m}}\right).$$ Further, if $m\geq 1637$, then $T_m^2<\frac{1}{2}$.
\end{lemma}
Define $\Psi(x,p):=\exp(2\pi ix/p)$. Where there is no risk of confusion, we write $\Psi(x)$.
\begin{lemma}\label{prop:RoyLemma9}\cite[Proof of Theorem 3]{CohenTrudgian2019} Let $p>3$ be a prime.
We have $$\sum_{j=1}^{p-1}\left\lvert \sum_{r=1}^{p-1}(-1)^{r}\Psi(-jr)\right\rvert =T_p \cdot p\log{p}.$$
\end{lemma}
\begin{rem}
    This statement appears in the proof of \cite[Theorem 3]{CohenTrudgian2019}. It then appears in \cite{Roy24} with the \say{$=$} replaced by a \say{$<$}, which the authors believe is a mistake. The inner sum is $i\tan(\pi j/p)$, so the left-hand side is $\sum_{j=1}^{p-1} \tan(\pi j/p)$; by pairing $j$
    and $p-j$ and using \eqref{eq:Tm_def}, it is easy to see that this equals the right-hand side.
 \end{rem}

\begin{lemma}\label{prop:RoyLemma1}\cite[Lemma 1]{Roy24}
Let $p>3$ be prime. For every integer $\ell\in(0,p-1)$, we have $\gamma_{\ell}(p-1)=-\alpha_{\ell}(p-1)$.    
\end{lemma}
\begin{lemma}\label{prop:RoyLemma3}\cite[Lemma 3]{Roy24}
Let $p>3$ be prime. Then $\sum_{\ell=0}^{p-2}\lvert \alpha_{\ell}(p-1)\rvert=2^{\omega(p-1)}\varphi(p-1).$
\end{lemma}

\begin{lemma}\label{prop:RoyLemma5}\cite[Lemma 5]{Roy24}
    Let $p>3$ be prime. For any $a\in [1,p-1]$, we have $$(-1)^a=\frac{1}{p}\sum_{s=1}^{p-1}(-1)^s\sum_{t=0}^{p-1}\Psi(t(a-s)).$$
\end{lemma}

\begin{lemma}\label{prop:RoyLemma4} Let $p>3$ be prime and select an integer $\ell\in[1,p-1]$. For any non-principal characters $\chi_1,\ldots,\chi_{\ell}$ and distinct integers $0\leq x_1,\ldots,x_{\ell}\leq p-1$, we have $\left\lvert \sum_{a=1}^{p}\chi_1(a+x_1)\ldots \chi_{\ell}(a+x_{\ell})\right\rvert\leq (\ell-1)\sqrt{p}$.
\end{lemma}
\begin{proof}
    When $\ell\in[2,p-1]$, this is \cite[Lemma 4]{Roy24}. When $\ell=1$, this follows from the orthogonality of non-principal characters.
\end{proof}

\begin{lemma}\label{prop:FR}\cite[Part 3 of Lemma 2.2]{FR21} If $t\geq 3$, then $2^{\omega(t-1)}<t^{\frac{0.96}{\log{\log{t}}}}$.
\end{lemma}

\begin{lemma}\label{prop:RobinButBetter}
If $t\geq 10^{50}$, then $2^{\omega(t-1)}<t^{\frac{0.906}{\log{\log{t}}}}$.
\end{lemma}
\begin{proof}
    It is enough to prove that $\omega(t-1)<1.3069\frac{\log{t}}{\log{\log{t}}}$. The size of $t$ implies that the right-hand side is more than $31$, so we are done if $\omega(t-1)\leq 31$. Suppose that $\omega(t-1)=n\geq 32$. If $P_i$ is the product of the first $i$ primes, then $t-1\geq P_n$. It is therefore enough to have $1.3069\frac{\log{P_n}}{\log{\log{P_n}}}\geq n$ for every $n\geq 32$. With $\theta(x)$ the Chebyshev theta function, this is the same as $1.3069\frac{\theta(p_n)}{\log{\theta(p_n)}}\geq n$; this holds for each $32\leq n \leq 6563$. We use (3.12) and (3.14) from \cite{RS62}: respectively, these state that $\theta(x)>x\left(1-\frac{1}{2\log{x}}\right)$ for $x\geq 563$ and $p_n>n\log{n}$ for $n\geq 1$. We get
    \begin{align*}
        \frac{1.3069\theta(p_n)}{\log{\theta(p_n)}}>n &\impliedby \frac{1.3069(\log{n})\left(1-\frac{1}{2\log{(n\log{n})}}\right)}{\log{n}+\log{\left[(\log{n})\left(1-\frac{1}{2\log{(n\log{n})}}\right)\right]}}>1\\
        &\impliedby \frac{1-\frac{1}{2\log{(n\log{n})}}}{1+\frac{\log{\log{n}}}{\log{n}}}>\frac{1}{1.3069}\impliedby n\geq 6564.
    \end{align*}
\end{proof}

\section{Lehmer non-primitive roots}
\subsection{Determining the primes \texorpdfstring{$p$}{p} that have Lehmer non-primitive roots}\label{sec:1}

\begin{proof}[Proof of Theorem \ref{prop:Q_p}]
We use the following formula for $Q_p$, given in \cite[(10)]{Roy24}:
\begin{align}\label{eq:Qp_from_Roy}
    Q_p-\frac{\gamma_0(p-1)}{2}&=\frac{1}{2(p-1)}\left(\sum_{a=1}^{p-1}\sum_{\ell=1}^{p-2}\gamma_{\ell}(p-1)\chi^{\ell}(a)-\sum_{a=1}^{p-1}\sum_{\ell=0}^{p-2}\gamma_{\ell}(p-1)\chi^{\ell}(a)(-1)^{a+\bar{a}}\right).
\end{align}
As in \cite{Roy24}, we separate the right-hand side into two parts and bound them separately.
In fact, the first double sum vanishes; we have 
$$\sum_{a=1}^{p-1}\sum_{\ell=1}^{p-2}\gamma_{\ell}(p-1)\chi^{\ell}(a)=\sum_{\ell=1}^{p-2}\gamma_{\ell}(p-1)\sum_{a=1}^{p-1}\chi^{\ell}(a),$$
 which is $0$ because $\sum_{a=1}^{p-1}\chi^{\ell}(a)=0$ whenever $\ell\neq 0$.
Roy bounds the magnitude of the second double sum above by
\begin{align*}
    \frac{2\sqrt{p}}{p^2}(p\cdot T_p\log{p})^2 \sum_{\ell=0}^{p-2}\lvert \gamma_{\ell}(p-1)\rvert= 2T_p^2 \sqrt{p}\log^2{p}\sum_{\ell=0}^{p-2}\lvert \gamma_{\ell}(p-1)\rvert.
\end{align*}
However, the authors believe that there is a mistake in the subsequent step of Roy's argument, which we can fix as follows. The sum in the previous expression is
\begin{align*}
    \sum_{\ell=0}^{p-2}\lvert \gamma_{\ell}(p-1)\rvert
    &=p-1-\varphi(p-1)+\sum_{\ell=1}^{p-2}\lvert \alpha_{\ell}(p-1)\rvert \text{ by Lemma \ref{prop:RoyLemma1},}\\    &=p-1-2\varphi(p-1)+2^{\omega(p-1)}\varphi(p-1) \text{ by Lemma \ref{prop:RoyLemma3}}.
\end{align*}
Therefore the magnitude of the second double sum in \eqref{eq:Qp_from_Roy} is no larger than $$2T_p^2 \sqrt{p}\log^2{p}\left[2^{\omega(p-1)}\varphi(p-1)+p-1-2\varphi(p-1)\right].$$
We get
\begin{align*}
    \left\lvert Q_p-\frac{\gamma_0(p-1)}{2} \right\rvert &\leq \frac{T_p^2 \sqrt{p}\log^2{p}}{p-1}\left[2^{\omega(p-1)}\varphi(p-1)+p-1-2\varphi(p-1)\right].
\end{align*}
Since $\gamma_0(p-1)=p-1-\varphi(p-1)$, we will have $Q_p>0$ if we can show that 
$$p-1>\varphi(p-1)+\frac{2\varphi(p-1)T_p^2 \sqrt{p}\log^2{p}}{p-1}\left[2^{\omega(p-1)}-2\right]+2T_p^2 \sqrt{p}\log^2{p}.    
$$
We claim that this holds for $p\geq p_0:=2.10\times 10^{13}$. Observe that $\varphi(p-1)\leq (p-1)/2$, because $p-1$ is even. Therefore
\begin{align}
    &Q_p>0\impliedby p-1>2T_p^2 \sqrt{p} \log^2{p}\cdot 2^{\omega(p-1)}. \label{eq:QpWin}
\end{align}
It follows from Lemma \ref{prop:CTLemma1} that $2T_p^2\log^2{p}<\frac{8}{\pi^2}(1.549+\log{p})^2$ if $p\geq 3$. By this and Lemma \ref{prop:FR}, in order to satisfy \eqref{eq:QpWin} it is enough to have
$$p-1>\frac{8}{\pi^2}(1.549+\log{p})^2 \sqrt{p}\cdot p^{0.96/\log{\log{p}}}.$$
With $0.96/\log{\log{p_0}}<0.280418=:c$, it is enough to have $
    p-1>\frac{8}{\pi^2}(1.549+\log{p})^2 p^{1/2+c}$. This holds for $p=p_0$; we now show that when $p\geq p_0$, the left-hand side increases faster than the right-hand side, so that $Q_p>0$ for any $p\geq p_0$.

The gradient of the left-hand side is 1. On the right, we have\begin{align*}
    \frac{d}{dp}\left(\frac{8}{\pi^2}(1.549+\log{p})^2 p^{1/2+c}\right)&=\frac{8}{\pi^2}\left[\frac{2(1.549+\log{p})}{p^{1/2-c}}+\frac{(1/2+c)(1.549+\log{p})^2}{p^{1/2-c}}\right]\\
    &<\frac{8}{\pi^2}\left[\frac{2(1.549+\log{p_0})}{p_0^{0.219582}}+\frac{0.780418(1.549+\log{p_0})^2}{p_0^{0.219582}}\right],
\end{align*} which is less than $0.8422$ because $\frac{\log{p}}{p^{0.5-c}}$ and $\frac{\log^2{p}}{p^{0.5-c}}$ are both decreasing when $p\geq p_0$.

Assume now that $p<p_0$. We have $p_1 p_2 \ldots p_{13}>3.04\times 10^{14}>p_0$. So $p-1$ has no more than $12$ distinct prime factors.

Now, suppose that for some positive integer $b$, we have \begin{align}\label{eq:QpWinConvenient} 1>\frac{8}{\pi^2}\frac{(\log{p}+1.549)^2}{\sqrt{p}}\cdot 2^b+\frac{1}{p}.\end{align} If $b=\omega(p-1)$, then by \eqref{eq:QpWin} and the bound on $2T_p^2\log^2{p}$, we will have $Q_p>0$.

If $b=\omega(p-1)=12$, we require \begin{align}\label{eq:conditionOmega12}1&>\frac{8R}{\pi^2}\frac{(\log{p}+1.549)^2}{\sqrt{p}}+\frac{1}{p},
\end{align} where $R=4096$. This holds at $p=1.096\times 10^{13}$ and the right-hand side is decreasing when $p\geq 55$, so it must hold for all $p\geq 1.096\times 10^{13}$.

Now, assume only that $\omega(p-1)\leq 12$. For fixed $p$, the right-hand side of \eqref{eq:QpWinConvenient} is increasing with respect to $b$. If \eqref{eq:QpWinConvenient} holds for some $p$ and $b$, it must therefore hold for that $p$ and all smaller $b$. Since \eqref{eq:QpWinConvenient} holds for every $p\geq 1.096\times 10^{13}$ and $b=12$, it must hold for every $p\in (1.096\times 10^{13}, 2.10\times 10^{13})$ and $b=\omega(p-1)$. That is, $Q_p>0$ if $p\geq 1.096\times 10^{13}$.

We now need a more targeted strategy. Perhaps there are not many primes $p$ such that $\omega(p-1)=12$ and $p< 1.096\times 10^{13}$. If we could list them, we could find an LNPR for each one, which would settle the case of $\omega(p-1)=12$.

To do this, we use the algorithm in Section \ref{sec:algorithm}, which, given positive integers $B$ and $n$, returns all primes $p$ such that $p\leq B$ and $\omega(p-1)=n$. Given $(B,n)=(1.096\times 10^{13},12)$, the output is the empty set. Thus $Q_p>0$ whenever $\omega(p-1)\geq 12$.

Suppose that $b=\omega(p-1)=11$. In \eqref{eq:conditionOmega12} above, we substitute $R=2048$; the new inequality holds when $p\geq 2.227\times 10^{12}$. There are 787 primes $p$ such that $p<2.227\times 10^{12}$ and $\omega(p-1)=11$, and they all have LNPRs.

This reasoning is repeated for $6\leq b \leq 10$; a summary appears in Table \ref{tab:omegaChecks}.

\begin{table}
    \centering
    \begin{tabular}{|c|c|c|c|c|}
    \hline
        $\omega(p-1)$ & $R$ in \eqref{eq:conditionOmega12} & Modified \eqref{eq:conditionOmega12} holds if & Number of primes $p$ & All have LNPRs?\\
    \hline
        12 & 4096 & $p\geq 1.096\times 10^{13}$ & 0 & Yes (vacuously)\\
        11 & 2048 & $p\geq 2.227\times 10^{12}$ & $787$ & Yes\\
        10 & 1024 & $p\geq 4.466 \times 10^{11}$ & $22\,288$ & Yes \\
        9 & 512 & $p\geq 8.822\times 10^{10}$ & $199\,693$ & Yes \\
        8 & 256 & $p\geq 1.713\times 10^{10}$ & $808\,988$ & Yes \\
        7 & 128 & $p\geq 3.257 \times 10^{9}$ & $1\,694\,118$ & Yes \\
        6 & 64 & $p\geq 6.044\times 10^{8}$ & $1\,967\,435$ & Yes \\
    \hline
    \end{tabular}
    \caption{A summary of the computations}
    \label{tab:omegaChecks}
\end{table}

If $b=\omega(p-1)=5$, we put $R=32$ in \eqref{eq:conditionOmega12}, which will hold if $p\geq 1.089\times 10^8$. The earlier argument then shows that $Q_p>0$ whenever $p\geq 1.089\times 10^8$. By computation, the authors verified that $Q_p>0$ whenever $11\leq p < 1.089\times 10^8$. It is readily checked that $Q_p=0$ if $p\in\{3,5,7\}$.
\end{proof}

\subsection{Finding primes \texorpdfstring{$p$}{p} up to a given height with a given value of \texorpdfstring{$\omega(p-1)$}{ω}}\label{sec:algorithm}
Let $B$ and $n$ be positive integers. Here, we consider the problem of listing primes $p\leq B$ such that $\omega(p-1)=n$. Our algorithm is split into three parts.
\begin{enumerate}
    \item Find all squarefree numbers $s\leq B-1$ such that $\omega(s)=n$.
    \item For each $s$ found in the previous step, find all numbers $q\leq B-1$ such that $\text{rad}(q)=s$, where $\text{rad}(q)$ is the product of the distinct primes dividing $q$.
    \item For each $q$ found in the previous step, select the values of $q+1$ that are prime.
\end{enumerate}

Steps (1) and (2) are done recursively. Step (3) merely requires a primality test. For Step (1), let $S(n,\ell,c)$ be the set of squarefree positive integers no greater than $n$, with exactly $c$ distinct prime factors, the least of which is at least $p_\ell$. Then our desired output is $S(B-1,1,n)$. Now, consider the set $S(n,\ell,c)$, with $c>1$. The least prime factor of any of its elements must be in $\{p_\ell,p_{\ell+1},\ldots,p_{\pi(n)}\}$. Partition the set according to which prime it is, and write $S_{\ell},S_{\ell+1},\ldots,S_{\pi(n)}$. However, for any $\ell \leq q \leq \pi(n)$, we have $S_q=p_q \times S(n/p_q, q+1,c-1)$. It follows that if $c>1$, then $$S(n,\ell,c)=\bigcup_{\ell \leq q \leq \pi(n)} p_q\times S(n/p_q, q+1,c-1).$$ When $c=1$, $S(n,\ell,c)$ is the set of primes between $p_\ell$ and $n$ inclusive, which completes our recursive algorithm. It is clear that we could keep track of the prime factorisation of each member of $S(n,\ell,c)$; this will be necessary for the next step.

For Step (2) we ask, equivalently, for the positive integers $q'\leq \frac{B-1}{s}$ such that any prime dividing $q'$ also divides $s$; the required values of $q$ are exactly the $sq'$. Given some real $n$ and a set of primes $F$, write $T(n,F)$ for the set of positive integers not exceeding $n$ whose prime factors are contained in $F$. For each $s$ given at Step (1), we want to find $T\left(\frac{B-1}{s},\{p\text{ prime}:p\mid s\}\right)$.

Again, we partition $T(n,F)$ according to least prime divisor; if $n\geq 1$, we get $\{1\}$ and sets $T_{q_1},T_{q_2},\ldots,T_{q_t}$ where $q_1,\ldots q_t$ are the primes in $F$. If $n<1$, $T(n,F)$ is empty. But for any $1\leq j \leq t$, $T_{q_j}=q_j\times T(n/q_j,\{p\in F:p\geq q_j\}).$ Thus $$T(n,F)=\{1\}\cup \bigcup_{q\in F}q\times T(n/q, \{p\in F: p\geq q\}).$$ Further, if $n\geq 1$ is less than every element of $F$, then $T(n,F)=\{1\}$. We now have a recursive algorithm for finding $T(n,F)$.

\begin{rem}
    In Step (1), we do not need to consider $q$ as large as $\pi(n)$. If $k$ is the greatest integer such that $p_k p_{k+1}\ldots p_{k+c-1}\leq n$, then clearly the least prime factor of any element of $S(n,\ell,c)$ cannot be greater than $p_k$. It then suffices to take $l\leq q \leq k$.
\end{rem}

\section{\texorpdfstring{$k$}{k}-consecutive Lehmer numbers}
In this section, we prove Theorem \ref{prop:BetterTheorem2}. For any $x \not \equiv 0\pmod{p}$, $\overline{x}$ will always mean the representative in $[1,p-1]$ of the inverse of $x$ modulo $p$. For any $j\not \equiv -a\pmod{p}$, define $a_j:=(-1)^{a+j+\overline{a+j}}$.

\begin{lemma}\label{lem: bound on sum of products of a_j_i}
    Let $p>3$ be prime and choose integers $n$, $k$ such that $0<n\leq k < p$. Select integers $0\leq j_1<\ldots<j_n\leq k-1$ and let $S:=\left\lvert\sum_{a=1}^{p-k}a_{j_1}\ldots a_{j_n}\right\rvert$. We have $S\leq B(n,p,k)$, where $$B(n,p,k)= \begin{cases}
        ((2n-2)\sqrt{p}+k)(T_p^n \log^n p) & \text{if }n \text{ is even,}\\
        (2n\sqrt{p}+k-1)(T_p^{n+1} \log^{n+1} p) & \text{if }n \text{ is odd.}
    \end{cases}$$
\end{lemma}

\begin{proof}
    We note first that $a_{j_i}$ is well-defined for any $1\leq a\leq p-k$ and $1\leq i \leq n$. The exponent of $(-1)$ in $a_{j_1}\ldots a_{j_n}$ is    $$\sum_{i=1}^n (a+j_i+\overline{a+j_i}) = na+(j_1+\ldots+j_n) +\sum_{i=1}^n \overline{a+j_i}.$$
    Suppose first that $n$ is even. Then we have
    $$S =\left\lvert\sum_{a=1}^{p-k}(-1)^{(j_1+\ldots+j_n) +\sum_{i=1}^n \overline{a+j_i}}\right\rvert=\left\lvert\sum_{a=1}^{p-k}(-1)^{\sum_{i=1}^n \overline{a+j_i}}\right\rvert,$$
    and by Lemma \ref{prop:RoyLemma5}, the sum equals
    \begin{align*}
        &\frac{1}{p^n}\sum_{a=1}^{p-k}\prod_{i=1}^n \left(\sum_{s_i=1}^{p-1}(-1)^{s_i}\sum_{t_i=0}^{p-1} \Psi\left(t_i((\overline{a+j_i})-s_i)\right)\right)\\
        &= \frac{1}{p^n}\sum_{t_1,\dots,t_n=0}^{p-1}\sum_{a=1}^{p-k} \Psi\left(\sum_{i=1}^{n}t_i\left(\overline{a+j_i}\right)\right)\left(\sum_{s_1=1}^{p-1}(-1)^{s_1} \Psi(-t_1s_1)\right)\ldots \left(\sum_{s_n=1}^{p-1}(-1)^{s_n} \Psi(-t_ns_n)\right)\\
        &=\frac{1}{p^n}\sum_{t_1,\dots,t_n=0}^{p-1}\left(\sum_{s_1=1}^{p-1}(-1)^{s_1} \Psi(-t_1s_1)\right)\ldots \left(\sum_{s_n=1}^{p-1}(-1)^{s_n} \Psi(-t_ns_n)\right)\sum_{a=1}^{p-k} \Psi\left(\sum_{i=1}^{n}t_i\left(\overline{a+j_i}\right)\right).\\
    \end{align*}
    If $t_i=0$ for some $i$, then
    $\sum_{s_i=1}^{p-1}(-1)^{s_i} \Psi(-t_is_i)=\sum_{s_i=1}^{p-1}(-1)^{s_i} =0$ because $p-1$ is even, so we restrict to $t_i\in[1, p-1]$. To bound
    $\left\lvert\sum_{a=1}^{p-k} \Psi\left(\sum_{i=1}^{n}t_i\left(\overline{a+j_i}\right)\right)\right\rvert$, let
    $$N(x)=\sum_{i=1}^n t_i\prod_{\substack{{m=1}\\ m\neq i}}^n(x+j_m),D(x)=\prod_{i=1}^n(x+j_i)\text{ and }g(x)=\sum_{i=1}^n \frac{t_i}{x+j_i}=\frac{N(x)}{D(x)}.$$
    We will argue that we have $(N(x),D(x))=1$ over $\F_p[x]$. If not, then for some $1\leq l\leq n$ we have $(x+j_l)\mid N(x)$, so $N(-j_l)\equiv 0\pmod p$. Now,
    $$N(-j_l)= t_l\prod_{\substack{m=1\\ m\neq l}}^{n}(-j_l+j_m),$$
    but since $1\leq t_l\leq p-1$ and $j_l\not\equiv j_m\pmod p$, we must have $N(-j_l)\not\equiv 0 \pmod p$.
    Now, $g$ has $n$ poles, each of degree $1$, so that $\deg(g_\infty)=n$. Summing over all of $\F_p$ except for the poles $-j_i$, \cite[Theorem 5]{Bombieri1966OnES} gives
    \begin{align*}\left\lvert\sum_{a\not\in\{-j_1,\ldots,-j_n\}} \Psi\left(t_1\left(\overline{a+j_1}\right)+\ldots + t_n\left(\overline{a+j_n}\right)\right)\right\rvert&\leq (2n-2)\sqrt{p}+1\\
    \implies \left\lvert\sum_{a=1}^{p-k} \Psi\left(t_1\left(\overline{a+j_1}\right)+\ldots + t_n\left(\overline{a+j_n}\right)\right)\right\rvert&\leq (2n-2)\sqrt{p}+k,\end{align*} by removing from the sum the $k-n\leq k-1$ values of $a$ that are not poles.
    Hence
    \begin{align*}
        S &\leq \frac{(2n-2)\sqrt{p}+k}{p^n} \sum_{t_1,\dots,t_n=1}^{p-1}\prod_{i=1}^n\left\lvert\sum_{s_i=1}^{p-1}(-1)^{s_i} \Psi(-t_is_i)\right\rvert,
    \end{align*}
    and for each $i$ we have
    $$\sum_{t_i=1}^{p-1}\left\lvert\sum_{s_i=1}^{p-1}(-1)^{s_i} \Psi(-t_is_i)\right\rvert=T_p \cdot p\log p$$
    by Lemma \ref{prop:RoyLemma9}, from which the result follows. If instead $n$ is odd, then
    \begin{align*}
        &S=\left\lvert\sum_{a=1}^{p-k}(-1)^{a+\sum_{i=1}^n \overline{a+j_i}}\right\rvert\\
        &\leq \frac{1}{p^{n+1}}\sum_{t_0,\dots,t_n=1}^{p-1}\left\lvert\sum_{a=1}^{p-k} \Psi\left(t_0a+t_1\left(\overline{a+j_1}\right)+\ldots + t_n\left(\overline{a+j_n}\right)\right)\right\rvert\prod_{i=0}^n\left\lvert\sum_{s_i=1}^{p-1}(-1)^{s_i} \Psi(-t_is_i)\right\rvert.
    \end{align*}

   This time, take
    \begin{align*}N(x)&=t_0x\prod_{\substack{{m=1}}}^n(x+j_m)+\sum_{i=1}^n t_i\prod_{\substack{{m=1}\\ m\neq i}}^n(x+j_m), D(x)=\prod_{i=1}^n(x+j_i), \text{ and}\\ g(x)&=t_0x+\sum_{i=1}^n \frac{t_i}{x+j_i}=\frac{N(x)}{D(x)}.\end{align*} Note that $g$ now has $n+1$ poles (counting the pole at infinity). We obtain the following, from which the result follows:
    $$\left\lvert\sum_{a=1}^{p-k} \Psi\left(t_0a+t_1\left(\overline{a+j_1}\right)+\ldots + t_n\left(\overline{a+j_n}\right)\right)\right\rvert\leq 2n\sqrt{p}+k-1.$$
\end{proof}

\begin{lemma} \label{prop:BoundB}
    Let $p>3$ be prime and choose an integer $k\in[2,p)$. Let $B(n,p,k)$ be as in Lemma \ref{lem: bound on sum of products of a_j_i}. Then \begin{align}\label{eq:M(p,k)}\left\lvert M(p,k)-\frac{p-k}{2^k}\right\rvert \leq \frac{1}{2^k} \sum_{n=1}^k {\binom{k}{n}} B(n,p,k).\end{align}
\end{lemma}

\begin{proof}
    We write $e_n(x_0,x_1\ldots,x_r)$ for the sum of distinct products of $n$ of the $x_i$ (an elementary symmetric polynomial). First, note that $1-a_i$ is $2$ if $a+i$ is Lehmer, and $0$ if not. It follows that $M(p,k)$ is equal to
    \begin{align*}
        \frac{1}{2^k} \sum_{a=1}^{p-k} \prod_{i=0}^{k-1}(1-a_i)&= \frac{1}{2^k}\sum_{a=1}^{p-k} \sum_{n=0}^k(-1)^ne_n(a_0,\dots,a_{k-1})\\
        &=\frac{p-k}{2^k}+\frac{1}{2^k}\sum_{a=1}^{p-k} \sum_{n=1}^k(-1)^ne_n(a_0,\dots,a_{k-1}).
    \end{align*}
    The left-hand side of \eqref{eq:M(p,k)} is therefore
    \begin{align*}
        \frac{1}{2^k}\left\lvert \sum_{a=1}^{p-k}\sum_{n=1}^k(-1)^n\sum_{0\leq j_1<\ldots<j_n\leq k-1} a_{j_1}\ldots a_{j_n}\right\rvert 
        &\leq \frac{1}{2^k}\sum_{n=1}^{k}\sum_{0\leq j_1<\ldots <j_n\leq k-1}\left \lvert \sum_{a=1}^{p-k}a_{j_1}\ldots a_{j_n}\right\rvert\\
        &\leq \frac{1}{2^k} \sum_{n=1}^k {\binom{k}{n}}B(n,p,k), \text{ by Lemma \ref{lem: bound on sum of products of a_j_i}}.
    \end{align*}
\end{proof}

Upon taking $k=2$ and $k=3$, Lemma \ref{prop:BoundB} implies the following two results. For brevity, we write $K_p=T_p\log{p}$.
\begin{align}
    \label{eq:M(p,2)}\left\lvert M(p,2)-\frac{p-2}{4}\right\rvert &\leq \frac{1}{4}(6\sqrt{p}+4)K_p^2, \text{ and}\\
    \label{eq:M(p,3)}\left\lvert M(p,3)-\frac{p-3}{8}\right\rvert &\leq \frac{1}{8}(6\sqrt{p}K_p^4+2K_p^4+12\sqrt{p}K_p^2+15K_p^2).
\end{align}
One could derive analogous bounds for any integer $k\geq 2$.

By \eqref{eq:M(p,2)}, we will have $M(p,2)>0$ if we can show that $p-2>6K_p^2\sqrt{p}+4K_p^2$; we claim that this holds for $p\geq 200561$. By Lemma \ref{prop:CTLemma1}, we have $T_p^2<1/2$ for $p\geq 1637$. It is therefore enough to prove that $x>3\sqrt{x}\log^2x+2\log^2x+2$
    for all real $x\geq 200561$. This holds for $x=200561$, and since both functions are differentiable on $x\geq 200561$, it is sufficient to show that the left-hand side always has greater derivative. Now
    $$\frac{d}{dx}(3\sqrt{x}\log^2x +2\log^2x+2)=\frac{3\log^2 x}{2\sqrt{x}}+\frac{6\log x}{\sqrt{x}}+\frac{4\log x}{x},$$ which is less than $1$ when $x=200561$. Further,
    $\frac{3\log^2 x}{2\sqrt{x}}$ is decreasing for $x>e^4$, $\frac{6\log x}{\sqrt{x}}$ is decreasing for $x>e^2$, and $\frac{4\log x}{x}$ is decreasing for $x>e$. So
    $\frac{d}{dx}(3\sqrt{x}\log^2x +2\log^2x+2)<1$
    for all $x\geq 200561$, as needed.

    We then use computation to find a pair of consecutive Lehmer numbers for primes below $200561$; every prime other than $3$ and $7$ admits such a pair. It follows that $M(p,2)$ is nonzero exactly when $p\notin \{3,7\}$. It is also possible to use \eqref{eq:M(p,3)}, along with the stronger upper bound for $T_p$ given in Lemma \ref{prop:CTLemma1}, to show that $M(p,3)>0$ when $p>4.0061\times 10^{11}$. The authors carried out a similar computation (which took around 32 hours), checking every prime below $4.0061\times 10^{11}$; the result was that $M(p,3)>0$ exactly when $p\notin \{3,5,7,11,19,31\}$. This proves the first two claims in Theorem \ref{prop:BetterTheorem2}.

    For the claim about other values of $k$, first assume that $p\geq 10^{13}$. Combining Lemmas \ref{lem: bound on sum of products of a_j_i} and \ref{prop:BoundB}, we get
    \begin{align*}
        \left\lvert M(p,k)-\frac{p-k}{2^k}\right\rvert &\leq \frac{1}{2^k}\sum_{n=1}^{k} \binom{k}{n}(2n\sqrt{p}+k)(T_p\log{p})^{n+1}\\
        &< \frac{1}{2^k}(2k\sqrt{p}+k)(T_p\log{p})(1+T_p\log{p})^{k}\\
        &<\frac{k}{2^k}(2\sqrt{p}+1)\left(\frac{2}{\pi}\log{p}+1.987\right)^{k+1}, \text{ by Lemma \ref{prop:CTLemma1}.}
    \end{align*} The bound $n\leq k$ is not too wasteful; it is worst for small $n$, where $(T_p \log{p})^{n+1}$ is much smaller than $(T_p \log{p})^{k+1}$.
    We therefore have $M(p,k)>0$ if \begin{align*}
    \sqrt{p}&>k\left[\frac{1}{\sqrt{p}}+\left(2+\frac{1}{\sqrt{p}}\right)\left(1.987+\frac{2}{\pi}\log{p}\right)^{k+1}\right]\\
    \impliedby \sqrt{p}&>k\left(2+\frac{1}{\sqrt{p}}\right)\left[\frac{1}{2\sqrt{p}+1}+\left(1.987+\frac{2}{\pi}\log{p}\right)^{k+1}\right]\\
    \impliedby \sqrt{p}&>2.001k\left(1.988+\frac{2}{\pi}\log{p}\right)^{k+1},
    \end{align*} which fails if $p\in[3,10^{13})$. If it holds, we have $p\geq 10^{13}$ and therefore $M(p,k)>0$.

\section{\texorpdfstring{$k$}{k}-consecutive Lehmer primitive roots}

\begin{lemma}\label{lem: bound on sum of products of characters and a_j_i}
    Let $p>3$ be prime and choose integers $n$, $k$ such that $0<n\leq k<p$. Select integers $0\leq j_1<\ldots < j_n\leq k-1$ and choose $k$ (not necessarily distinct) Dirichlet characters $\chi_0\ldots,\chi_{k-1}$ of modulus $p$. Let $$S=\left\lvert \sum_{a=1}^{p-k}\chi_0(a)\chi_1(a+1)\ldots 
    \chi_{k-1}(a+k-1) a_{j_1}\ldots a_{j_n}\right\rvert.$$ We have $S\leq C(n,p,k)$, where
    $$C(n,p,k)=\begin{cases}
        (k+n-1)\sqrt{p} \cdot T_p^n \log^n p & \text{if }n \text{ is even,}\\
        (k+n)\sqrt{p}\cdot T_p^{n+1} \log^{n+1}{p} & \text{if }n \text{ is odd.}
    \end{cases}$$
\end{lemma}
\begin{proof}
   As in Lemma \ref{lem: bound on sum of products of a_j_i}, for even $n$ we have
    $$
        S=\left\lvert\sum_{a=1}^{p-k}\chi_0(a)\ldots \chi_{k-1}(a+k-1)(-1)^{\sum_{i=1}^n \overline{a+j_i}}\right\rvert.$$
    The sum is
    \begin{align*}
        \frac{1}{p^n}\sum_{t_1,\dots,t_n=0}^{p-1}\sum_{a=1}^{p-k} \chi_0(a)\ldots \chi_{k-1}(a+k-1)\Psi\left(\sum_{i=1}^{n} t_{i}\left(\overline{a+j_{i}}\right)\right) \prod_{m=1}^{n}\left(\sum_{s_m=1}^{p-1}(-1)^{s_m} \Psi(-t_m s_m)\right),
    \end{align*} and we again get no contribution if any $t_m$ is $0$. We now use \cite{CochranePinner2006} to bound
    \begin{align}\label{eq:evenCPsum}\left\lvert\sum_{a=1}^{p-k} \chi_0(a)\ldots \chi_{k-1}(a+k-1)\Psi\left(\sum_{i=1}^{n} t_{i}\left(\overline{a+j_{i}}\right)\right) \right\rvert,\end{align} and will adopt the notation from that paper. First, select some primitive element $\eta$ of the group of characters modulo $p$. For each $0\leq i \leq k-1$, write $\chi_i=\eta^{m_i}$ for some $1\leq m_i\leq p-1$. With $d=\gcd(m_0,\dots,m_{k-1})$, we have
   $$\chi_0(a)\ldots \chi_{k-1}(a+k-1)=\eta^d(a^{m_0/d}(a+1)^{m_1/d} \ldots (a+k-1)^{m_{k-1}/d}),$$
   so we choose $g(x)=x^{m_0/d}(x+1)^{m_1/d} \ldots (x+k-1)^{m_{k-1}/d}$, and $f(x)=\sum_{i=1}^n \frac{t_i}{x+j_i}$.

   Observe that we have $f(x)=\frac{r(x)}{q(x)}$,
   where
   $$r(x)=\sum_{i=1}^n t_i\prod_{\substack{{m=1}\\ m\neq i}}^n(x+j_m)\text{ and }q(x)=\prod_{i=1}^n(x+j_i).$$
    We showed in Lemma \ref{lem: bound on sum of products of a_j_i} that $(r(x),q(x))=1$, and it is clear that $\deg{r}<\deg{q}$. As in \cite{CochranePinner2006}, we must identify the factors of $q(x)$ that are present in $g(x)$:
    $$q(x)=\prod_{i=1}^n(x+j_i)^{e_i}\text{ and }g(x)=\prod_{i=1}^n(x+j_i)^{w_i} \prod_{\substack{0\leq h \leq k-1\\h\not\in\{j_1,\ldots,j_n\}}} (x+h)^{s_i},$$
    where $e_i=1$, $w_i=m_{j_i}/d$ and $s_h={m_h/d}$. In the notation of \cite{CochranePinner2006}, we have $M=0$, $R=n$, $r=k-n$, $D_i=1$ for all $i$, $d_h=1$ for all $h$, from which it follows that $L=k+n$. By \cite[(1.9)]{CochranePinner2006}, we have
    \begin{align}\label{eq:evenCPbound}
        \left\lvert \sum_{a\not \in \{-j_1,\ldots,-j_n\}}\chi_0(a)\ldots 
        \chi_{k-1}(a+k-1) \Psi\left(\sum_{i=1}^{n}t_i\left(\overline{a+j_i}\right)\right)\right\rvert
        \leq (k+n-1)\sqrt{p},\end{align} so \eqref{eq:evenCPsum} also does not exceed $(k+n-1)\sqrt{p}$. This follows because the summand in \eqref{eq:evenCPbound} vanishes when $a\in \{p-k+1,\ldots,p\}\setminus \{-j_1,\ldots,-j_n\}$.
    We get 
    \begin{align*}
        S&\leq \frac{1}{p^n}\sum_{t_1,\dots,t_n=1}^{p-1}\left\lvert\sum_{a=1}^{p-k} \chi_0(a)\ldots \chi_{k-1}(a+k-1)\Psi\left(t_1\left(\overline{a+j_1}\right)+\ldots + t_n\left(\overline{a+j_n}\right)\right)\right\rvert\\
        &\times \left\lvert\left(\sum_{s_1=1}^{p-1}(-1)^{s_1} \Psi(-t_1s_1)\right)\ldots \left(\sum_{s_n=1}^{p-1}(-1)^{s_n} \Psi(-t_ns_n)\right)\right\rvert\\
        &\leq (k+n-1)\sqrt{p} \cdot T_p^n \log^n p.
    \end{align*}
    For odd $n$,
    \begin{align*}
        S&\leq \frac{1}{p^{n+1}}\sum_{t_0,\dots,t_n=1}^{p-1}\left\lvert\sum_{a=1}^{p-k} \chi_0(a)\ldots \chi_{k-1}(a+k-1)\Psi\left(t_0a+\sum_{i=1}^{n}t_i\left(\overline{a+j_i}\right)\right)\right\rvert\\
        & \hspace{3cm}\times \prod_{m=0}^n\left\lvert\sum_{s_m=1}^{p-1}(-1)^{s_m} \Psi(-t_m s_m)\right\rvert.
    \end{align*}

    This time, we take
    $$f(x)=t_0x+\sum_{i=1}^n \frac{t_i}{x+j_i}=p(x)+\frac{r(x)}{q(x)},$$
    where 
    $$p(x)=t_0x,\, r(x)=\sum_{i=1}^n t_i\prod_{\substack{{m=1}\\ m\neq i}}^n(x+j_m)\text{ and } q(x)=\prod_{i=1}^n(x+j_i).$$
    The only difference in this case is that $M=\deg{p(x)}=1$, rather than $0$. Proceeding as before yields $S\leq (k+n)\sqrt{p}\cdot T_p^{n+1} \log^{n+1}{p}$.
\end{proof}
\begin{lemma} \label{prop:N(p,k) result}Let $p>3$ be prime and choose a positive integer $k<p$. Define $\theta_{p-1}:=\frac{\varphi(p-1)}{p-1}$, and let $C(n,p,k)$ be as in Lemma \ref{lem: bound on sum of products of characters and a_j_i}. Then
    $$\left\lvert N(p,k)- \frac{\theta^k_{p-1} (p-k)}{2^k}\right\rvert
        \leq \frac{(2^{\omega(p-1)}\theta_{p-1})^k}{2^k}\left[\sum_{n=1}^k\binom{k}{n}C(n,p,k)+(k-1)(\sqrt{p}+1)\right].$$
\end{lemma}

\begin{proof}
    We begin with the following indicator function:
    $$\theta_{p-1} \sum_{d\mid p-1} \frac{\mu(d)}{\varphi(d)} \sum_{\chi_d} \chi_d(a)=\begin{cases}
        1 & \text{if }a \text{ is a primitive root,}\\
        0 & \text{otherwise,}
    \end{cases}$$
    where the inner sum is over all characters modulo $p$ that are of order $d$. With $e_n(a_0,\ldots,a_{k-1})$ (which we abbreviate to $e_n$) as before, we find that $N(p,k)$ equals
    \begin{align*}
        &\sum_{a=1}^{p-k}\prod_{\ell=0}^{k-1}\left(\theta_{p-1} \sum_{d_{\ell}\mid p-1} \frac{\mu(d_\ell)}{\varphi(d_\ell)} \sum_{\chi_{d_\ell}} \chi_{d_\ell}(a)\right)
        \left(\frac{1-a_\ell}{2}\right)\\
        &= \frac{\theta_{p-1}^k}{2^k} \sum_{\substack{d_0,\ldots,d_{k-1}\\d_i\mid p-1 \forall i}} \frac{\mu(d_0)\ldots \mu(d_{k-1})}{\varphi(d_0)\ldots \varphi(d_{k-1})}\sum_{\chi_{d_0}, \dots, \chi_{d_{k-1}}} \sum_{a=1}^{p-k}\chi_{d_0}(a)\ldots\chi_{d_{k-1}}(a+k-1)\sum_{n=0}^k(-1)^n e_n.
    \end{align*}

    Consider the contribution when $n=0$. Separating the case where each $d_i$ is 1 gives
    \begin{align*}
        &\frac{\theta_{p-1}^k}{2^k} \sum_{d_0,\ldots,d_{k-1}\mid p-1} \frac{\mu(d_0)\ldots \mu(d_{k-1})}{\varphi(d_0)\ldots \varphi(d_{k-1})}\sum_{\chi_{d_0}, \dots, \chi_{d_{k-1}}} \sum_{a=1}^{p-k}\chi_{d_0}(a)\ldots\chi_{d_{k-1}}(a+k-1)\\
        &= \frac{\theta_{p-1}^k}{2^k} \left[ \sum_{a=1}^{p-k}1+\sum_{\substack{d_0,\ldots, d_{k-1}\mid p-1\\ d_i\text{ not all }1}} \frac{\mu(d_0)\ldots \mu(d_{k-1})}{\varphi(d_0)\ldots \varphi(d_{k-1})}\sum_{\chi_{d_0}, \dots, \chi_{d_{k-1}}} \sum_{a=1}^{p-k}\chi_{d_0}(a)\ldots\chi_{d_{k-1}}(a+k-1)\right].
    \end{align*}

    It follows that $N(p,k)-\frac{\theta^k_{p-1} (p-k)}{2^k}$ equals
    \begin{align*}
        &\frac{\theta_{p-1}^k}{2^k} \sum_{d_0,\ldots,d_{k-1}\mid p-1} \frac{\mu(d_0)\ldots \mu(d_{k-1})}{\varphi(d_0)\ldots \varphi(d_{k-1})} \sum_{\chi_{d_0}, \dots, \chi_{d_{k-1}}}\sum_{a=1}^{p-k}\chi_{d_0}(a)\ldots\chi_{d_{k-1}}(a+k-1)\sum_{n=1}^k(-1)^n e_n\\
        &+\frac{\theta_{p-1}^k}{2^k} \sum_{\substack{d_0,\ldots,d_{k-1}\mid p-1\\ d_i \text{ not all }1}} \frac{\mu(d_0)\ldots \mu(d_{k-1})}{\varphi(d_0)\ldots \varphi(d_{k-1})}\sum_{\chi_{d_0}, \dots, \chi_{d_{k-1}}} \sum_{a=1}^{p-k}\chi_{d_0}(a)\ldots\chi_{d_{k-1}}(a+k-1)=A+B,
    \end{align*}
    say. Now $e_n=\sum_{0\leq j_1<\ldots<j_n\leq k-1} a_{j_1}\ldots a_{j_n},$ so
    \begin{align*}
    \lvert A\rvert &\leq \frac{\theta_{p-1}^k}{2^k} \sum_{d_0,\ldots,d_{k-1}\mid p-1} \left\lvert \frac{\mu(d_0)\ldots \mu(d_{k-1})}{\varphi(d_0)\ldots \varphi(d_{k-1})}\right\rvert \sum_{\chi_{d_0}, \dots, \chi_{d_{k-1}}}\sum_{n=1}^k\binom{k}{n}C(n,p,k)\\
        &\leq \frac{\theta_{p-1}^k}{2^k} (2^{\omega(p-1)})^k\sum_{n=1}^k\binom{k}{n}C(n,p,k)
    \end{align*}
   by Lemma~\ref{lem: bound on sum of products of characters and a_j_i}. As for $B$, we have
    $$
        \lvert B\rvert \leq \frac{\theta_{p-1}^k}{2^k} \sum_{\substack{d_0,\ldots,d_{k-1}\mid p-1\\ d_i \text{ not all }1}} \left\lvert\frac{\mu(d_0)\ldots \mu(d_{k-1})}{\varphi(d_0)\ldots \varphi(d_{k-1})} \right\rvert \sum_{\chi_{d_0}, \dots, \chi_{d_{k-1}}} \left\lvert\sum_{a=1}^{p-k}\chi_{d_0}(a)\ldots\chi_{d_{k-1}}(a+k-1)\right\rvert.$$

        Now, bound $\left\lvert\sum_{a=1}^{p-k}\chi_{d_0}(a)\ldots\chi_{d_{k-1}}(a+k-1)\right\rvert$: if some $\chi_{d_i}$ is the principal character, then $\chi_{d_i}(a+i)=1$ for any $a\in [1,p-k]$, so we can delete this factor without changing the sum. After deleting all principal characters, apply Lemma \ref{prop:RoyLemma4}; we must add a correction term of $(k-1)$ because our sum does not include the $k$ integers $p-k+1,\ldots,p$. The $-1$ occurs because at least one non-principal character $\chi_{d_j}(a+j)$ (say) remains, so the summand vanishes at $p-j$. This gives $(k-1)\sqrt{p}+(k-1)$.
        
        \begin{align*}
        \lvert B \rvert &\leq \frac{\theta_{p-1}^k}{2^k} (k-1)(\sqrt{p}+1)\sum_{\substack{d_0,\ldots,d_{k-1}\mid p-1\\ d_i \text{ not all }1}} \left\lvert\frac{\mu(d_0)\ldots \mu(d_{k-1})}{\varphi(d_0)\ldots \varphi(d_{k-1})} \right\rvert \sum_{\chi_{d_0}, \dots, \chi_{d_{k-1}}} 1\\
        &\leq\frac{\theta_{p-1}^{k}}{2^k}(k-1)(\sqrt{p}+1)2^{k\omega(p-1)}.
    \end{align*}
\end{proof}

We now prove Theorem \ref{prop:BetterTheorem3}. Lemmas \ref{lem: bound on sum of products of characters and a_j_i} and \ref{prop:N(p,k) result} imply that we have $N(p,k)>0$ if \begin{align*}
    p-k&>2^{k\omega(p-1)}\left[\sum_{n=1}^{k}\binom{k}{n}(k+n)(T_p \log{p})^{n+1} \sqrt{p}+(k-1)(\sqrt{p}+1)\right]\\
    \impliedby p-k&>2^{k\omega(p-1)} \left[2k\sqrt{p}\sum_{n=1}^{k}\binom{k}{n}(T_p\log{p})^{n+1}+2k\sqrt{p}\right]\\
    \impliedby p-k&>2^{k\omega(p-1)}\cdot 2k\sqrt{p} \cdot (1+T_p\log{p})^{k+1}\\
    \impliedby \sqrt{p}&>k\left[\frac{1}{\sqrt{p}}+2p^\frac{0.906k}{\log{\log{p}}}\left(1.987+\frac{2}{\pi}\log{p}\right)^{k+1}\right],
\end{align*} using Lemmas \ref{prop:RobinButBetter} and \ref{prop:CTLemma1}. The size of $p$ implies that $N(p,k)>0$ if \begin{align*}
    \sqrt{p}&>2.001k p^{\frac{0.906k}{\log{\log{p}}}}\left(1.987+\frac{2}{\pi}\log{p}\right)^{k+1} \\
    \impliedby \frac{1}{2}\log{p}&>\frac{\log{(2.001k)}}{q}+\frac{0.906k}{\log{q}}+\frac{(k+1)\log\left(1.987+\frac{2}{\pi}q\right)}{q},
\end{align*} where we have written $q=\log{p}$. Evidently, if this holds when $q=q_0$, it must hold when $q\geq q_0$. One can then verify that the values in Table \ref{tab:Theorem3Compare} are correct.

\section*{Acknowledgements}
The authors thank Tim Trudgian for suggesting the problem and for giving helpful feedback. The second author thanks Mike Mossinghoff for a very helpful discussion about the computations involved in the proof of Theorem \ref{prop:Q_p}. The authors also acknowledge the use of GPT-6 Luna to proofread the manuscript, and to write some of the code used for computations. Both authors received an Australian Government Research Training Program Scholarship.

\bibliographystyle{plain}
\bibliography{refs}
\end{document}